\documentclass[a4paper,10pt]{amsproc}
\usepackage[hmargin=23mm,top=16mm,bottom=16mm,includeheadfoot,
  headheight=10pt,headsep=13pt,footskip=14pt]{geometry}
\AddToHook{cmd/@settitle/before}{\global\topskip=14pt\relax}
\usepackage[T1]{fontenc}
\usepackage{lmodern}
\usepackage{amssymb}
\usepackage[protrusion=true,expansion=false]{microtype}
\usepackage[hidelinks]{hyperref}
\hypersetup{
  pdftitle={Permutation stability of the integral special linear group and applications},
  pdfauthor={Andreas Thom},
  bookmarksnumbered=true,bookmarksdepth=2}
\newtheorem{mainresult}{Theorem}
\newtheorem{maincor}[mainresult]{Corollary}

\newtheorem{theorem}{Theorem}[section]
\newtheorem{lemma}[theorem]{Lemma}
\newtheorem{proposition}[theorem]{Proposition}
\numberwithin{equation}{section}
\DeclareMathOperator{\SL}{SL}
\DeclareMathOperator{\Sp}{Sp}
\DeclareMathOperator{\Sym}{Sym}
\DeclareMathOperator{\St}{St}
\newcommand{\Z}{\mathbb Z}
\newcommand{\N}{\mathbb N}
\newcommand{\R}{\mathbb R}
\newcommand{\id}{\mathrm{id}}
\newcommand{\abs}[1]{\lvert#1\rvert}
\newcommand{\arxiv}[1]{\href{https://arxiv.org/abs/#1}{arXiv:#1}}

\title{Permutation stability of the integral special linear group and applications}
\author{Andreas Thom}
\address{Institute of Geometry, TU Dresden, 01062 Dresden, Germany}
\email{andreas.thom@tu-dresden.de}
\date{December 13, 2026}
\begin{document}
\begin{abstract}
We prove that $\SL(d,\Z)$ and $\Sp(2g,\Z)$ are flexibly stable
in permutations for $d\geq6$ and $g\geq5$, respectively. It follows
that Deligne's infinite cyclic central extension of $\Sp(2g,\Z)$ is
non-sofic for $g\geq5$.
\end{abstract}
\maketitle
\setcounter{tocdepth}{1}
\tableofcontents

\section{Introduction}

Suppose that permutations of a finite set satisfy the defining
relations of a group up to a small error. Can one obtain a genuine
action by changing the permutations on a small proportion of the set
and allowing a small relative increase in its size?

For maps $f,g:X\to Y$ with $X$ finite and nonempty, we write
$d_X(f,g)=\abs{\{x\in X:f(x)\ne g(x)\}}/\abs X$. A sequence
of maps $\sigma_n:G\to\Sym(X_n)$ is an \emph{asymptotic action} if
\[
 d_{X_n}\bigl(\sigma_n(gh),\sigma_n(g)\sigma_n(h)\bigr)\longrightarrow0
 \qquad(g,h\in G).
\]
We call $Y_n\supseteq X_n$ a \emph{flexible enlargement} if
$\abs{Y_n}/\abs{X_n}\to1$. We extend permutations by the identity
on the added points. The group $G$ is \emph{flexibly $P$-stable} if
every asymptotic action admits a flexible enlargement and homomorphisms
$\tau_n:G\to\Sym(Y_n)$ such that
\[
 d_{Y_n}\bigl(\sigma_n(g),\tau_n(g)\bigr)\longrightarrow0
 \qquad(g\in G).
\]
An asymptotic action is a \emph{sofic approximation} if every
nonidentity element fixes a proportion of points tending to zero.
A countable group is \emph{sofic} if it admits such an approximation.

The notion of soficity goes back to Gromov \cite{Gromov} and the
terminology to Weiss \cite{Weiss}. Glebsky and Rivera \cite{GR}
studied stability of equations in permutations. Arzhantseva and
P\u{a}unescu \cite[\S3]{AP} observed that stability of the defining
relations is independent of the choice of finite presentation.
This gives the usual notion of $P$-stability, in which $Y_n=X_n$.
Becker and Lubotzky \cite[\S4.4]{BL} introduced the flexible
variant considered here.

Our main result is the following theorem:
\begin{mainresult}\label{thm:main}
\leavevmode\par\nobreak
\indent\makebox[1.6em][l]{\textup{(i)}}The group $\SL(d,\Z)$ is flexibly $P$-stable for $d\geq6$.

\indent\makebox[1.6em][l]{\textup{(ii)}}The group $\Sp(2g,\Z)$ is flexibly $P$-stable for $g\geq5$.
\end{mainresult}

By the congruence subgroup theorem of Bass, Lazard and Serre
\cite{BLS}, Mennicke \cite{Men}, and Bass, Milnor and Serre \cite{BMS},
each correcting action factors through reduction modulo an integer.
In particular, every sofic approximation of either group in the
indicated range can be corrected to one by actions of congruence
quotients.

At Oberwolfach in 2011, Bowen asked how one might classify sofic
approximations and, more specifically, whether every sofic approximation
of a free subgroup of $\SL(3,\Z)$ extends to one of $\SL(3,\Z)$
\cite[Questions~7 and~8]{OWR}. In 2018 Becker and Lubotzky
\cite[Theorem~1.3\textup{(i)}]{BL} showed that infinite sofic Kazhdan
groups fail to be $P$-stable. In 2019 Bowen and Burton
\cite[Theorem~1.1]{BB} showed that flexible correction for sofic
approximations of $\mathrm{PSL}(d,\Z)$ in any one dimension $d\geq5$
would yield a non-sofic group. Even this weaker form of stability
fails for $\mathbb F_2\times\Z$ and $\mathbb F_2\times\mathbb F_2$
by a theorem of Ioana \cite[Theorem~D]{Io}.

In his Cambridge lectures in 2020, Becker asked whether $\SL(d,\Z)$
is flexibly $P$-stable \cite[Question~4.5]{BeckerNotes}. Later that year
Becker and Chapman \cite[Theorem~1.3]{BC} proved the uniform version
for $d\geq3$, where the multiplication defect is assumed to be small
uniformly on all pairs of group elements. The pointwise question was
raised again by Lubotzky in 2021 \cite[slide~19]{LubSlides} and
subsequently recorded by Bradford \cite[\S6]{Bradford}.

As we recall in Section~\ref{sec:nonsofic}, flexible $P$-stability
passes to quotients by finite normal subgroups.
We can thus apply Theorem~\ref{thm:main}\textup{(i)} to the construction
of Bowen and Burton, who adjoin an involution interchanging the bases
of two free subgroups.

\begin{maincor}\label{cor:bowen}
For $d\geq6$, the group $\mathrm{PSL}(d,\Z)$ is flexibly $P$-stable.
Its Bowen--Burton mod~$2$ HNN extensions and their index-two amalgams
are non-sofic.
\end{maincor}

Our second application concerns the inverse image $E_g$ of
$\Sp(2g,\Z)$ in the universal covering group of $\Sp(2g,\R)$. Write
$Z$ for the infinite cyclic kernel of the projection onto $\Sp(2g,\Z)$.
Deligne \cite{Del} proved that every finite quotient of $E_g$ kills
$2Z$. Bannon asked whether $E_g$ is sofic \cite{Bannon}. For certain
$p$-adic symplectic lattices, Gohla and the author \cite{GT} obtained
a conditional non-soficity result for their universal central extensions, indicating a route to nonsoficity of such extensions via stability properties of the quotients.
In the integral case we can apply the proof of
Theorem~\ref{thm:main}\textup{(ii)} to the lifted root subgroups and obtain the following corollary.

\begin{maincor}\label{cor:deligne}
Deligne's central extension $E_g$ is non-sofic for $g\geq5$.
\end{maincor}

\noindent\textit{Remark.}
For $g\geq5$ and every $m\geq3$, the quotient $E_g/mZ$ is also
non-sofic. Indeed, the argument in Section~\ref{sec:deligne-cover}
detects the image of a generator of $2Z$, which survives in each
of these quotients.

\medskip

To explain the proof of Theorem~\ref{thm:main}, consider the elementary
matrices $u_{ij}(t)=1+tE_{ij}$. An asymptotic action respects the relation
\[
 [u_{ij}(r),u_{jl}(t)]=u_{il}(rt)
\]
asymptotically for each fixed pair $r,t$ and distinct $i,j,l$.
At the same time, bounded elementary generation bounds the number of factors needed to
write a matrix as a product of elementary matrices. Their parameters,
however, may vary with the approximation. In order to use bounded
generation we must therefore obtain uniform control of the relations
in both parameters. Once this is achieved, we can use results of Becker--Chapman \cite{BC} 
on uniform approximate actions. 
A related use of bounded generation and congruence
levels occurs in the work of Burger, Ozawa and the author on Ulam
stability \cite[proof of Theorem~5.1]{BOT}.

By the theorem of Stuck and Zimmer \cite{SZ} and Kun's decomposition
\cite{Kun}, it suffices to consider expanding sofic approximations of
central quotients. On expanding components Kun and the author \cite{KT}
constructed finite groups of almost automorphisms. Alekseev and the
author \cite{AT} extended the construction to partial bijections
between components. Burton and Juschenko \cite{BJ} used these groups
to compare orders of elements under normalizers, and our work is inspired 
by their techniques. In
Section~\ref{sec:lifts} we use them to lift the action of a finitely
generated central subgroup. In Section~\ref{sec:column} we apply this observation to a transvection
acting on a column and, in the symplectic case, to its action on
symmetric matrices.

For $d\geq5$, each elementary root subgroup of $\SL(d,\Z)$ is central
in a Kazhdan subgroup. This allows us to construct lifts that are
unique up to a uniform error. The key observation is that for $d\geq6$
there is enough room to make these lifts compatible. We thereby obtain
the Steinberg relations uniformly in the parameters. Taking a common multiple $m_n$ of the orders of the
lifted root generators, we may work over $\Z/m_n\Z$. In
Section~\ref{sec:cong} we use centrality of the Steinberg kernel
to bound, independently of $m_n$, the number of
relations needed to commute a bounded word of trivial matrix value
past a root element. Hence the multiplication defects of the chosen
bounded words almost commute with all root elements. In
Section~\ref{sec:finite-actions} we use the finite group of almost
automorphisms once more to absorb these defects into a finite extension
of the congruence quotient. We obtain a uniform approximate action of
this extension, to which the theorem of Becker and Chapman
\cite[Theorem~1.2]{BC} applies.

\subsection{Reduction to expanding approximations}\label{sec:red}

Let $G=\SL(d,\Z)$ with $d\geq6$ or $G=\Sp(2g,\Z)$ with $g\geq5$.
For a root $\alpha$ of type $A_{d-1}$ or $C_g$, respectively, let
$x_\alpha(t)$ denote the corresponding elementary matrix, with one
choice of signs throughout. Since $G$ is generated by its root subgroups
\cite{KPV} and $x_\alpha(t)=x_\alpha(1)^t$ for $t\in\Z$, the elements
$x_\alpha(1)$ generate $G$. Let $F$ be the free group on these generators and
include their inverses as labels. Generator permutations on $X_n$
define an $F$-action. In an asymptotic action, each fixed word agrees
up to vanishing Hamming error with the permutation prescribed for its
image in $G$. Conversely, if each word in $\ker(F\to G)$ fixes a
proportion of $X_n$ tending to one, choosing a word for each group
element gives an asymptotic action. It thus suffices to correct the
generator permutations.

For a finite labelled set $X$ with generator permutations $\sigma(s)$,
put
\[
 e(X)=\inf_{Y,\tau}\left(\frac{\abs{Y\setminus X}}{\abs X}
       +\max_s d_Y\bigl(\sigma(s),\tau(s)\bigr)\right),
\]
where $Y$ ranges over finite sets containing $X$, $\tau$ over actions
of $G$ on $Y$, and $s$ over the generators. Hence a sequence admits
a flexible correction precisely when $e(X_n)\to0$. It will suffice to
obtain this convergence on a further subsequence of every subsequence.
All componentwise errors are measured with the uniform probability
measure on the component. We call a sequence of labelled graphs
\emph{expanding} if there is an $h>0$ such that
$\abs{\partial A}\geq h\abs A$ whenever $A$ contains at most half the
vertices of any graph in the sequence. Here $\partial A$ counts the
labelled edges leaving $A$.

\begin{lemma}\label{lem:red}
It suffices to correct every expanding sofic approximation of a central
quotient of $G$ to an action of $G$ on a flexible enlargement.
\end{lemma}
\begin{proof}
Given an asymptotic action of $G$, first set aside the $F$-orbits on
which the action already factors through $G$. If the remaining vertices
have proportion tending to zero, we give them the trivial action.
Otherwise pass to a subsequence on which their proportion is bounded
below. Restriction to these vertices, with the normalized measure,
still gives an asymptotic action.

Consider the stabilizer in $F$ of a uniformly chosen vertex. Its law
is invariant under conjugation. By compactness of the space of
subgroups of $F$, these laws converge on a further subsequence. Each
word in $\ker(F\to G)$ fixes a proportion tending to one. The kernel
is countable, so the limiting stabilizer almost surely contains it.
We thus obtain an invariant random subgroup of $G$. A finite-index
subgroup of $F$ is isolated in the space of subgroups, since a finite
ball recording its entire rooted Schreier graph together with all
labelled edges determines the subgroup. If it contains $\ker(F\to G)$,
its orbit was set aside at the start. The limit therefore gives zero
mass to each such subgroup, and there are only countably many.

The group $G$ is a lattice in the connected simple real Lie group
$\SL(d,\R)$ or $\Sp(2g,\R)$, of real rank at least two and with
finite centre. The stabilizer theorem of Stuck and Zimmer
\cite{SZ}, in its lattice formulation \cite[\S2.7]{CP}, implies that
an ergodic invariant random subgroup is almost surely finite or
of finite index (see also \cite{BLT}). By ergodic decomposition and
the preceding paragraph our limit is concentrated on finite subgroups.
There are only countably many of these, so almost every one has a
finite conjugacy orbit. Its normalizer has finite index and its
centralizer in $G$ has finite index as well, since the finite subgroup
has finite automorphism group. For every root $\alpha$, this centralizer
contains $x_\alpha(k)$ for infinitely many integers $k$.
Each entry of the identity expressing commutation is a polynomial in
$k$. Thus each element of the finite subgroup commutes with the entire
root subgroup, and hence with $G$. In particular every noncentral
element fixes a proportion of vertices tending to zero.

It remains to distinguish the possible central stabilizers. The centre
of $G$ is finite. Choose a word for each of its elements and partition
$X_n$ according to the set of these words fixing a vertex. The fixed
set of each word is almost invariant under every generator by centrality.
Since the partition is finite, we can complete the restrictions of
each generator to permutations of the parts by changing
$o(\abs{X_n})$ values. This also changes each fixed word on only
$o(\abs{X_n})$ vertices. Passing to a subsequence, we may suppose
that each part has a limiting weight. Parts of positive limiting
weight correspond to subgroups $D\leq Z(G)$, since the limiting law
is supported on subgroups. On each such part, elements of $D$ fix
asymptotically all the vertices. Elements outside $D$ have fixed-point
proportion tending to zero, by the partition for central elements
and the preceding paragraph for the others. Choosing representatives
of the cosets therefore gives a sofic approximation of $G/D$. Parts
of vanishing weight may be given the trivial action.

The ambient Lie group has property~(T), hence so do its lattice $G$
and the quotient $G/D$ \cite{BHV}. Kun's theorem
\cite[Theorem~1]{Kun}, in the labelled formulation of
\cite[Theorem~2.5]{AT}, allows us to change a vanishing proportion of
the generator values so that the resulting components are uniformly
expanding. For each fixed radius the proportion of vertices with an
incorrect labelled Cayley ball still tends to zero. A diagonal choice
of radii $r_n\to\infty$ and averaging over components give
$\delta_n\to0$ such that, outside components of total weight $o(1)$,
the proportion of incorrect $r_n$-balls on each component is at
most $\delta_n$.

Any choice of one retained component at each index now gives an
expanding sofic approximation of the same quotient. In particular we
may choose a component on which $e(C)$ is maximal. The hypothesis gives
$e(C)\to0$ for this choice, so the bound is uniform over all retained
components. On each we choose a correction within $1/n$ of the
infimum. Their disjoint union adds $o(\abs{X_n})$ points and changes
$o(\abs{X_n})$ values of each generator. Giving the discarded
components the trivial action and restoring the genuine orbits set
aside at the start gives the required correction.
\end{proof}

\section{Lifts of central subgroups}\label{sec:lifts}

\subsection{Almost automorphisms of expanding components}\label{sec:clusters}

Let $P$ be an infinite Kazhdan group with finite symmetric generating
set $S$, and let $\rho_n$ be a sofic approximation of $P$ on $X_n$.
As in the proof of Lemma~\ref{lem:red}, Kun's theorem
allows us to edit the $S$-permutations so that their components are
uniformly expanding. We write $\rho_C$ for the edited labels on a component $C$.
The defect of a partial bijection $b$ of $C$ is the number of pairs
$(s,x)\in S\times C$ for which $b\rho_C(s)x=\rho_C(s)bx$ fails or
either side is undefined, divided by $\abs C$. Given
$\delta_n\downarrow0$, after passing to a subsequence we may choose
$\varepsilon_n,\eta_n\to0$ with $\delta_n/\varepsilon_n\to0$ as follows.
Apart from components of total weight $o(1)$, partial bijections of
defect at most $\varepsilon_n$ have classes in a finite group $H_C$.
Maps in the same class agree on at least $(1-\eta_n)\abs C$ points,
whereas maps in distinct classes agree on at most $\eta_n\abs C$
points. A representative of the product agrees with the composition
off $o(\abs C)$ points, uniformly in $C$ and in the two factors. This
is the one-component case of \cite[Lemma~4.2\textup{(1)--(3)}]{KTW},
in the form stated in \cite[Lemma~2.1]{BJ}. The construction uses the
fact that a partial bijection of defect at most a fixed multiple of
$\varepsilon_n$ can be changed on $o(\abs C)$ points to one of defect
at most $\varepsilon_n$ \cite[Proposition~3.3]{AT}.

A representative of $a\in H_C$ is undefined on at most
$\varepsilon_n\abs C$ points. We may therefore complete it arbitrarily
to a permutation $\widehat a$ of $C$, taking $\widehat 1=\id$. These
permutations almost commute with the generator labels uniformly in
$C$ and $a$, and the product and agreement estimates now give
\begin{equation}\label{eq:cluster}
 \sup_{C}\sup_{a,b\in H_C}d_C(\widehat{ab},\widehat a\,\widehat b)=o(1),
 \qquad
 \inf_{C,\ a\ne b}d_C(\widehat a,\widehat b)\geq 1-o(1).
\end{equation}
Both estimates are over the retained components. If a finite list
of word tests has vanishing total error, Markov's inequality first
gives a common error bound tending to zero off components of vanishing
weight. By slowing the diagonal choice we may then arrange that
$\varepsilon_n$ dominates this bound.

We shall use the same construction when the original labelled sets
already form an expanding sofic approximation. In this case it applies
directly to $C=X_n$ with its given labels. Indeed, the repair and
agreement estimates of \cite[Proposition~3.3 and Lemma~3.4]{AT} use
the common expansion bound and the proportions of correct balls.
To see why the latter suffice for the diagonal graph occurring in
the repair, let $K_R\subseteq C$ be the set of vertices with a correct
labelled $R$-ball. If $R\geq2r+2$, each pair in $K_R\times K_R$ has a
correct diagonal $r$-ball, since a word closes at the pair precisely
when it closes at both coordinates. By injectivity, the graph of any
partial bijection has at most $2\abs{C\setminus K_R}$ points outside
this set. This gives the estimate used in \cite[Theorem~3.4]{KT} and
\cite[Proposition~3.3]{AT}.

In order to turn the first estimate in \eqref{eq:cluster} into an
action we use the theorem of Becker and Chapman
\cite[Theorem~1.2]{BC}, in the form recalled in \cite[\S5]{AT}.
If $A_n$ is a finite group and $\phi_n:A_n\to\Sym(V_n)$ satisfies
\[
 \sup_{a,b\in A_n}d_{V_n}(\phi_n(ab),\phi_n(a)\phi_n(b))\to0,
\]
we obtain actions on $V'_n\supseteq V_n$ uniformly $o(1)$-close to
$\phi_n$ on $A_n$, with $\abs{V'_n\setminus V_n}=o(\abs{V_n})$.
Both bounds depend only on the displayed defect.

\subsection{Existence and uniqueness of lifts}\label{sec:powers}

Keep $P$, $S$ and $(\rho_n)$ as in Section~\ref{sec:clusters}. For
$z\in Z(P)$ and fixed $r\in\Z$, the powers $\rho_n(z)^r$ almost commute
with every generator. To compare a root subgroup in different Kazhdan
subgroups, we need this commutation uniformly in $r$.

We write $f_n\sim g_n$ if $d_{X_n}(f_n,g_n)\to0$ for maps on a common
domain $X_n$, and specify when this convergence is uniform in other
parameters. We often omit $n$ from the notation for a permutation.
For a subgroup $U\leq Z(P)$, we call a sequence of actions
$L_n:U\to\Sym(X'_n)$ on flexible enlargements $X'_n\supseteq X_n$ a
\emph{lift of $U$} if
$L_n(u)\sim\rho_n(u)$ for every fixed $u\in U$ and
\begin{equation}\label{eq:uc}
 \sup_{u\in U}d_{X'_n}\bigl([L_n(u),\rho_n(s)],\id\bigr)\to0
 \qquad(s\in P).
\end{equation}
Here $[a,b]=aba^{-1}b^{-1}$. For a single central element $z$ we call a
permutation $T_n\sim\rho_n(z)$ a lift if \eqref{eq:uc} holds with
$T_n^r$ in place of $L_n(u)$ and the supremum taken over $r\in\Z$.

\begin{lemma}\label{lem:lift}
Every finitely generated subgroup $U\leq Z(P)$ admits a lift along
$(\rho_n)$.
\end{lemma}
\begin{proof}
Since $U$ is finitely generated and abelian, we may choose generators
$v_1,\ldots,v_k$ of its cyclic summands. In these generators a
presentation of $U$ consists of the commutator relations and the
relations $v_i^{m_i}=1$ for the summands of finite order $m_i$.
Choose a word in $S$ for each $v_i$. By centrality, the evaluations of
these words in the edited labels almost commute with $S$. Moreover,
each defining relator of $U$ evaluates to the identity up to $o(1)$,
since it is a fixed relation in $P$. There are only finitely many of
these tests. We may thus choose the scales so that on every retained
component $C$ the generator words give classes $a_i\in H_C$ and all
the relator errors tend to zero uniformly in $C$.

For each defining relator $w$, the product estimate in \eqref{eq:cluster}
shows that $\widehat{w(a_1,\ldots,a_k)}$ agrees up to $o(1)$ with the
evaluation of $w$ in the generator words, hence with the identity.
Separation from the identity class gives $w(a_1,\ldots,a_k)=1$ in
$H_C$. Thus the $a_i$ commute and $a_i^{m_i}=1$ whenever $v_i$ has
finite order $m_i$. We obtain a homomorphism $U\to H_C$ with finite
abelian image $A_C$.

By \eqref{eq:cluster} the map $a\mapsto\widehat a$ is uniformly almost
multiplicative on $A_C$. Becker and Chapman's theorem gives an action
of $A_C$ on an enlargement of $C$, which we pull back to $U$. Both the
relative enlargement and the error tend to zero uniformly in $C$. We
take the disjoint union of these actions and use the trivial action on
the discarded components. The resulting action agrees asymptotically
with the original labels on the generators, hence on every fixed element
of $U$. Its values are uniformly close on the retained components to
representatives that almost commute with $S$. We thus obtain
\eqref{eq:uc} first for $s\in S$ and then, by the triangle inequality,
for every fixed $s\in P$.

To pass from the chosen subsequence to the original sequence we take,
for each $n$, the infimum of the sum of the relative enlargement,
the maximum error on the generators of $U$ and the maximum in \eqref{eq:uc} over
$s\in S$. Every subsequence admits a further subsequence on which this
infimum tends to zero, so it tends to zero along the original sequence.
We can also make finitely many such enlargements simultaneously by
adjoining all the added sets disjointly to $X_n$ and extending each
action by fixed points outside its own enlargement.
\end{proof}

A root subgroup may be central in several Kazhdan subgroups. We compare
its lifts by showing that an approximate intertwining map respects them
uniformly on the whole subgroup. Taking the identity map will give
uniqueness on a common enlargement.

Let $\rho_n$ on $X_n$ and $\beta_n$ on $Y_n$ be sofic approximations
of $P$. We
include any points adjoined in constructing the lifts in $X_n$ and
$Y_n$ before choosing the map. Suppose $F_n:X_n\to Y_n$ sends uniform
measure to uniform measure and satisfies
$F_n\rho_n(s)\sim\beta_n(s)F_n$ for every $s\in S$. Given two lifts
of a central subgroup $U$, evaluating a fixed word shows that $F_n$
asymptotically intertwines them at each fixed $u\in U$. For finitely
generated $U$ we obtain a uniform estimate.

\begin{lemma}\label{lem:powers}
For every finitely generated subgroup $U\leq Z(P)$ and any lifts
$L_n,L'_n$ of $U$ on $X_n,Y_n$, respectively, we have
\[
 \sup_{u\in U}d_{X_n}\bigl(F_nL_n(u),L'_n(u)F_n\bigr)\longrightarrow0.
\]
\end{lemma}
\begin{proof}
We first prove the estimate for all powers of a single $z\in Z(P)$.
Let $T_n,T'_n$ be lifts of $z$ on $X_n,Y_n$, respectively. Evaluating
a word for $z$ gives $F_nT_n\sim T'_nF_n$. In order to use expansion
with the same error for every exponent, we first arrange that the
labels commute exactly with $T_n$ and $T'_n$ on their respective sets.
Suppose $p,t\in\Sym(V)$ and $d_V(t^{-r}pt^r,p)\leq\delta$ for every
$r\in\Z$. Averaging the permutation matrix of $p$ under conjugation by
$\langle t\rangle$ gives a doubly stochastic matrix commuting with $t$.
Its entries on the graph of $p$ have average at least $1-\delta$.
The entries exceeding $1/2$ therefore form a $t$-equivariant partial
bijection agreeing with $p$ on at least $(1-2\delta)\abs V$ points.
Its domain and range are isomorphic unions of $t$-cycles. Their
complements have the same number of cycles of each length, so we can
extend the partial bijection to a permutation commuting with $t$.

By \eqref{eq:uc} this gives labels $q_s\sim\beta_n(s)$ commuting with
$T'_n$, and labels $p_s\sim\rho_n(s)$ commuting with $T_n$.
Since $F_n$ preserves uniform measure, we still have
$F_n\rho_n(s)\sim q_sF_n$. We compare both lifts with the powers of
a single class on each expanding component of the source. To this
end, we use the edited source labels $\rho_C$ and their groups $H_C$,
choosing the scales to include the word for $z$. Let $b_r$ denote
the chosen representative of the $r$th power of its class, so that
$b_0=\id$. The product estimate in \eqref{eq:cluster} and the uniform
commutation with the labels give
\begin{equation}\label{eq:step}
 \sup_r d_C(b_{r+1},b_rb_1)=o(1),\qquad
 \sup_{r\in\Z,\,s\in S}d_C(b_r\rho_C(s),\rho_C(s)b_r)=o(1),
\end{equation}
uniformly over the retained components.

Write $j:C\to X_n$ for the inclusion and $f=F_nj$. On each retained
component we shall need a common bound for the four errors
\[
 \begin{gathered}
 d_C(f\rho_C(s),q_sf),\qquad d_C(j\rho_C(s),p_sj),\\
 d_C(fb_1,T'_nf),\qquad d_C(jb_1,T_nj).
 \end{gathered}
\]
The first two have vanishing weighted average over $C$, since editing
the source changes a vanishing fraction of each label. For the last two
we use that $b_1$ agrees on $C$ up to $o(1)$ with the edited word for
$z$, while the edits change that fixed word on $o(\abs{X_n})$ points
in total. Their weighted averages therefore vanish as well. Thus we may discard components of
vanishing weight so that all four errors are uniformly $o(1)$.
Only finitely many tests entered this choice, and \eqref{eq:step}
continues to hold on the same components for every $r$.

For each $r$ consider the agreement set of $fb_r$ and $(T'_n)^rf$
on $C$. Both maps intertwine $\rho_C(s)$ with $q_s$ up to $o(1)$
uniformly in $r$. For $fb_r$ this follows from \eqref{eq:step} and the
fact that $b_r$ preserves uniform measure on $C$. For $(T'_n)^rf$ it
follows from the exact commutation of $q_s$ with $T'_n$. Hence a
generator edge can leave the agreement set only at a point where at
least one of the two intertwining identities fails. By expansion there
is $\theta_n\to0$ such that the distance $a_r=d_C(fb_r,(T'_n)^rf)$
belongs to $[0,\theta_n]\cup[1-\theta_n,1]$ for every retained $C$
and every $r$. On the other hand, precomposing both maps defining
$a_r$ by the permutation $b_1$ preserves their distance. We obtain
\[
 \abs{a_{r+1}-a_r}
 \leq d_C(b_{r+1},b_rb_1)+d_C(fb_1,T'_nf)=o(1).
\]
Since $a_0=0$ and consecutive terms cannot cross the gap between the
two intervals, we have $a_r\leq\theta_n$ for every $r\in\Z$.

Applying the same argument to $j,p_s,T_n$ in place of $f,q_s,T'_n$,
we obtain $\sup_r d_C(jb_r,T_n^rj)=o(1)$. Postcomposing with $F_n$
can only decrease this distance. Thus $F_nT_n^rj$ and $(T'_n)^rF_nj$
are both uniformly close to $fb_r$. Averaging over the components gives
$\sup_{r\in\Z}d_{X_n}(F_nT_n^r,(T'_n)^rF_n)\to0$ along the chosen
subsequence, and hence along the original sequence by the subsequence
criterion.

Now choose generators $v_1,\ldots,v_k$ of $U$. Applying the estimate
just proved with $T_n=L_n(v_i)$ and $T'_n=L'_n(v_i)$ gives
\[
 \sup_{r\in\Z}
 d_{X_n}\bigl(F_nL_n(v_i)^r,L'_n(v_i)^rF_n\bigr)\longrightarrow0
 \qquad(1\leq i\leq k).
\]
Since $U$ is abelian, every $u\in U$ has the form
$v_1^{r_1}\cdots v_k^{r_k}$. Moving $F_n$ past these $k$ factors
in turn bounds $d_{X_n}(F_nL_n(u),L'_n(u)F_n)$ by the sum of the
displayed suprema, since precomposition and postcomposition by
permutations preserve the distance. This bound tends to zero uniformly
in $u$.
\end{proof}

Taking $F_n$ to be the identity gives uniform uniqueness on $U$ for
any two lifts on a common enlargement. The cyclic argument gives the
same conclusion for all powers of any two lifts of a central element
$z$. We shall use this after restriction to a Kazhdan subgroup
containing $z$ whenever the restricted approximation is sofic.

\section{Uniform relations for the root subgroups}\label{sec:column}

Let $G$ be as in Section~\ref{sec:red} and fix a sofic approximation
of a central quotient of $G$ on $X_n$. We write $\sigma_n(s)$ for the
label of the image of $s\in G$. The elementary matrices $x_\alpha(t)$
satisfy addition in each root subgroup and the Chevalley commutator
formula for distinct nonopposite roots. We take the signs and the
order of the factors from the corresponding matrix identities, which
are polynomial identities with integral coefficients.

Our first aim is to represent each additive root group by an action on
a common enlargement $W_n$ of $X_n$. We write $T_{\alpha,n}(t)$ for
the resulting permutation, and mostly suppress $n$ in the proof. A
uniform estimate on the parameters means an estimate for their supremum
in the normalized Hamming distance on $W_n$.

\begin{proposition}\label{prop:stein}
The root groups admit lifts $T_{\alpha,n}$ with respect to Kazhdan
subgroups $P_\alpha$ containing them in their centres. On a common
flexible enlargement these lifts satisfy the Chevalley commutator
relations with error tending to zero uniformly in both parameters.
\end{proposition}

\begin{proof}
We first record how we shall pass from a fixed element acting on an
abelian group to a whole root subgroup. Suppose that a Kazhdan subgroup
$Q$ in the approximated group acts by automorphisms on finite abelian groups $B_n$. Let
$U\leq Z(Q)$ be finitely generated, with lift $T$ on $W_n$. Suppose we
have maps $L:B_n\to\Sym(W_n)$ with uniform multiplication defect
$\delta_n\to0$ and
\begin{equation}\label{eq:covfixed}
 \sup_{v\in B_n}d_{W_n}\bigl(\sigma_n(s)L(v)\sigma_n(s)^{-1},
 L(sv)\bigr)\longrightarrow0\qquad(s\in Q\text{ fixed}).
\end{equation}
On $W_n\times B_n$ use the diagonal labels
$s(x,v)=(\sigma_n(s)x,sv)$. These form a sofic approximation of $Q$,
since the second coordinate is an action and the first is a sofic
approximation. The map $F_n(x,v)=L(v)x$ preserves uniform measure,
and \eqref{eq:covfixed} says it asymptotically intertwines the labels.
On the source, $u(x,v)=(T(u)x,uv)$ is a lift of $U$, since its first
coordinate is a lift and its second commutes with the $Q$-action.
Lemma~\ref{lem:powers} therefore gives
\[
 \sup_{u\in U}\mathbb E_{v\in B_n}
 d_{W_n}\bigl(T(u)L(v)T(u)^{-1},L(uv)\bigr)\longrightarrow0.
\]
Write $\Delta_u(v)$ for the distance under the expectation. Both maps
of $v$ have multiplication defect at most $\delta_n$. Hence
$\Delta_u(v)\leq\Delta_u(v+w)+\Delta_u(w)+2\delta_n$. Averaging over
$w$ gives
\begin{equation}\label{eq:roottransport}
 \sup_{u\in U,\,v\in B_n}\Delta_u(v)\longrightarrow0 .
\end{equation}

\smallskip
\noindent\textit{The special linear group.}
Consider first $G=\SL(d,\Z)$, and write $u_{ij}(t)=1+tE_{ij}$.
For $i\ne j$ let $P_{ij}$ fix the vector $e_i$ and the covector $e_j^*$.
Its diagonal blocks in the coordinate order $i,\{i,j\}^c,j$ are
$1,A,1$ with $A\in\SL(d-2,\Z)$, and $u_{ij}(\Z)$
is central. For distinct $a,b,l$ the subgroup fixing $e_a,e_b$ and
$e_l^*$ has diagonal blocks $I_2,A,1$ with
$A\in\SL(d-3,\Z)$. Its centre contains both
$u_{al}(\Z)$ and $u_{bl}(\Z)$. Finally, for $i,j\ne l$
we shall use the subgroup of $P_{ij}$ supported off $l$, whose middle
block also has size $d-3$.

All these groups have property~(T). Indeed, over $\R$ the middle
block is a perfect special linear group of size at least three. Its
commutators with each adjacent rectangular block generate that block,
and commutators between the rectangular blocks generate the corner.
Thus the real algebraic group is perfect and its only simple quotient
up to isogeny is of type $A_{h-1}$, with $h\geq3$. Its real points
have property~(T) by \cite[Lemma~2.2]{Cor}. The integral points form
a lattice, since the integral unipotent radical is cocompact in the
real unipotent radical and $\SL(h,\Z)$ is a lattice in $\SL(h,\R)$.
Each subgroup fixes a nonzero vector, so it meets
the scalar centre trivially and its restriction of the approximation
is sofic.

Apply Lemma~\ref{lem:lift} to the root groups in $P_{ij}$ and to the
two-entry groups in the second family. We choose a common enlargement for these
finitely many lifts. On the
subgroup fixing $e_a,e_b,e_l^*$, the restriction of the two-entry lift
to either axis and the corresponding $T_{al}$ or $T_{bl}$ lift the
same central root group. By Lemma~\ref{lem:powers} they agree uniformly
on that axis. In particular all entries in a column commute up to a
uniform $o(1)$.

Let $m_n\geq2$ be the least common multiple of the orders of the
permutations $T_{ij,n}(1)$, taking $m_n=2$ if all are trivial. For a fixed
column $l$ take $B_n=(\Z/m_n\Z)^{d-1}$ and put
$L(v)=\prod_{a\ne l}T_{al}(v_a)$ in increasing order of $a$.
Interchanging factors and adding within each root group gives a uniform
multiplication defect tending to zero. The copy of
$\SL(d-1,\Z)$ supported off $l$ acts linearly on $B_n$. To
establish \eqref{eq:covfixed} it suffices to check a fixed elementary
matrix $s=u_{pq}(a)$ in this copy, since these matrices generate it
\cite{KPV}. On an axis indexed by $k\ne q$, the matrix $s$ belongs to
$P_{kl}$ and fixes the axis. On the $q$-axis it sends $t e_q$ to
$t e_q+at e_p$. It normalizes the subgroup fixing $e_p,e_q,e_l^*$,
and conjugates $u_{ql}(t)$ to $u_{pl}(at)u_{ql}(t)$. Thus
$t\mapsto\sigma_n(s)T_{ql}(t)\sigma_n(s)^{-1}$ and the restriction
of the two-entry lift to $t(e_q+ae_p)$ lift the same central subgroup
there. Lemma~\ref{lem:powers} compares them uniformly in $t$, and the
axis comparisons then give \eqref{eq:covfixed} on the whole column.

Now apply \eqref{eq:roottransport} with $Q$ the subgroup of $P_{ij}$
supported off $l$ and $U=u_{ij}(\Z)$. On the $j$-axis we obtain
$[T_{ij}(r),T_{jl}(t)]\sim T_{il}(rt)$ uniformly in $r,t$. On an
axis $k\ne j,l$ we obtain uniform commutation. Together with the
same-column commutations and the reversed commutator identities, these
are all the relations in type $A$.

\smallskip
\noindent\textit{The symplectic group.}
For $G=\Sp(2g,\Z)$ fix a symplectic basis
$e_1,f_1,\ldots,e_g,f_g$. An isotropic coordinate summand $W$ is
spanned by a selection of these vectors, at most one from each
hyperbolic pair. Let $P_W$ fix $W$ pointwise. With a decomposition
$W\oplus V_0\oplus W^*$ adapted to the form, $P_W$ contains the
central group
\[
 u_W(B)=
 \begin{pmatrix}I&0&B\\0&I&0\\0&0&I\end{pmatrix},
 \qquad B=B^{\mathsf t}:W^*\longrightarrow W .
\]
Here symmetry refers to the entries of the matrix, including its
diagonal entries, so the same description applies modulo an even
integer. The copy of $\SL(W)$ on $W\oplus W^*$ conjugates $u_W(B)$
to $u_W(sBs^{\mathsf t})$.

We shall use the pointwise stabilizers of summands of ranks
$k=1,2,3$, including those obtained by integral changes of basis
inside an isotropic coordinate summand. The Levi factor is $\Sp(V_0)$,
of rank $g-k\geq2$. After extending scalars to $\R$, the first layer
of the unipotent radical is $W_{\R}\otimes (V_0)_{\R}$, generated by differences
$s v-v$ under the Levi factor. Bracketing $w\otimes v$ with
$w'\otimes v'$ gives the symmetric tensor
$\langle v,v'\rangle(w\otimes w'+w'\otimes w)$ up to sign. These
tensors span the symmetric corner over $\R$.
Thus the group is perfect and \cite[Lemma~2.2]{Cor} applies again.
Passing to the lattice of integral points gives property~(T) for $P_W$.
As before it meets the centre trivially.

For every root $\alpha$, the image of $x_\alpha(1)-1$ is an isotropic
coordinate summand $D_\alpha$, of rank one for a long root and two
for a short root. Relative to $D_\alpha$ and its dual the root
subgroup is a symmetric shear, hence central in $P_{D_\alpha}$.
Use this subgroup as $P_\alpha$ in Lemma~\ref{lem:lift}. For each
summand $U$ of rank at most three used below, take a lift of the entire
additive group of symmetric shears in $P_U$. If $V\subseteq U$ is a
summand, then $P_U\subseteq P_V$. Hence a lift on $P_V$ and the
restriction of the corner lift on $P_U$ agree uniformly on the shears
supported on $V$, by Lemma~\ref{lem:powers}. This applies in particular
to each root lift $T_\alpha$ with $D_\alpha\subseteq U$.

Now fix an isotropic coordinate summand $W$ of rank five, with basis
$v_1,\ldots,v_5$. We construct a map on its symmetric matrices from
the individual entry lifts. Write $D_i=v_iv_i^{\mathsf t}$ and
$S_{ij}=v_iv_j^{\mathsf t}+v_jv_i^{\mathsf t}$ for $i<j$. Each
entry axis is a root subgroup, with the sign prescribed by our choice
of root matrices. Two axes supported on at most three indices have
uniformly commuting lifts, since both agree uniformly with axes of
one additive corner lift. It remains to compare $S_{ij}$ and $S_{kl}$
when $i,j,k,l$ are distinct. The identity
\[
 S_{ij}=(v_i+v_j)(v_i+v_j)^{\mathsf t}-D_i-D_j
\]
holds over $\Z$. In the corner on $\langle v_i,v_j\rangle$ it expresses
the lift at $tS_{ij}$, up to uniform $o(1)$, as the product of the
three rank-one lifts with parameters $t,-t,-t$. Use the same identity
for $uS_{kl}$. A direction in the first triple and a direction in the
second form part of an integral basis of $W$, since each is primitive
on its own pair of indices and the pairs are disjoint. The two
rank-one lifts thus agree uniformly with axes of the lift on their
common rank-two summand. Moving the first three factors past the last
three proves uniform commutation also in this case.

There are only finitely many signed coordinate choices and auxiliary
summands in these comparisons. Take a common flexible enlargement
and let $m_n\geq2$ be a common multiple of the exponents of all the
lift images. For the additive group $B_n$ of symmetric $5\times5$
matrices over $\Z/m_n\Z$, define $L(B)$ as the product
of its entry lifts in a fixed order. The commutations just proved and
addition on each axis show that $L$ has uniformly vanishing
multiplication defect.

To establish \eqref{eq:covfixed}, take a fixed elementary matrix
$s=I+aE_{pq}$ in $\SL(W)$. For an entry avoiding $q$, $s$ fixes
its supporting summand pointwise, so its label commutes uniformly with
that entry lift. For an entry involving $q$, let $U$ be spanned by its
indices together with $p$. Then $\operatorname{rank}U\leq3$ and $s$
normalizes $P_U$. Conjugation by $\sigma_n(s)$ on the corner lift of
$P_U$ and substitution of $B\mapsto sBs^{\mathsf t}$ give lifts of
the same parametrized corner. By Lemma~\ref{lem:powers} they agree
uniformly. Comparing the axes in this corner therefore gives the
required covariance for the entry under consideration, including all
entries of its conjugate. Multiplication over the fifteen axes gives
\eqref{eq:covfixed} for $s$. Elementary generation \cite{KPV} gives
it for every fixed $s\in\SL(W)$.

For $z(r)=I+rE_{ij}$ acting on $W$, let
$Q\leq\SL(W)$ fix its $i$th basis vector and $j$th dual basis
vector. Its middle block is $\SL(3,\Z)$, so $Q$ has
property~(T) by the linear case. On the full symplectic space it fixes
$D_\alpha$ pointwise for the root $x_\alpha(r)$ induced by $z(r)$.
With the chosen root parametrizations, $z(r)$ acts as
$x_\alpha(\varepsilon r)$ for a fixed sign $\varepsilon\in\{1,-1\}$
depending on the signed basis. Thus $r\mapsto T_\alpha(\varepsilon r)$
is a lift of $z(\Z)$ on $Q$. Formula~\eqref{eq:roottransport}
now gives conjugation by this lift on
the entire symmetric corner, uniformly for $r$ and $B$.

For clarity, on a diagonal entry and on the off-diagonal entry with
indices $i,j$ this calculation gives
\begin{align*}
 z(r)tE_{jj}z(r)^{\mathsf t}
  &=tE_{jj}+rt(E_{ij}+E_{ji})+r^2tE_{ii},\\
 z(r)t(E_{ij}+E_{ji})z(r)^{\mathsf t}
  &=t(E_{ij}+E_{ji})+2rtE_{ii}.
\end{align*}
For an off-diagonal entry with indices $j,k$, where $k\ne i,j$,
the added entry is $rt(E_{ik}+E_{ki})$. All entries avoiding $j$ are
fixed. Since $L$ is uniformly almost additive and agrees with the root
lifts on the axes, these are the Chevalley relations with both parameters
uniform, with their integral coefficients.

To exhaust the pairs, write each short root as a signed sum of two
distinct coordinate weights and each long root as twice a signed
weight. If two roots have compatible signs on their common indices,
choose those signed coordinates for $W$ so that both root groups lie
in its symmetric corner. Otherwise there is exactly one conflicting
index. Order the roots so that the first is short, and choose the
signs on the support of the second to make its coefficients positive.
On the conflicting index the first root is now negative. On its other
index it is already positive if the index is shared, and otherwise we
choose the sign to make it positive. Thus the first root acts in the
Levi and the second lies in the corner. There are at most
four indices altogether, so the chosen coordinates extend to a
summand of rank five. The conjugation formula thus gives the required
relation. For the reverse order we use $[b,a]=[a,b]^{-1}$.
\end{proof}

\section{Finite actions and congruence quotients}\label{sec:finite-actions}

\subsection{Bounded presentation modulo the centre}\label{sec:cong}

We now pass from the root relations to finite groups. Let $\Phi$ be
the root system $A_{d-1}$ or $C_g$, and write $x_\alpha(t)$ for the
corresponding root matrix. We first show that the number of relations
needed to commute a word of bounded length and trivial matrix value
past a root element is bounded independently of the modulus.
For a commutative ring $A$ with identity, the Steinberg group
$\St(\Phi,A)$ has one generator $X_\alpha(t)$ for each root $\alpha$
and each $t\in A$. Its defining relations are addition in each root
subgroup and the Chevalley commutator relations for pairs of distinct,
nonopposite roots \cite[\S5]{Mil}, \cite{Lav}. Sending $X_\alpha(t)$ to
$x_\alpha(t)$ maps this group onto the subgroup generated by the root
matrices in $\SL(d,A)$ or $\Sp(2g,A)$, respectively. We count a generator or its inverse as one letter.
The area of a word is the least number of conjugates of defining
relators or their inverses whose product is that word in the free group.
We set the area equal to infinity if there is no such expression.

\begin{lemma}\label{lem:k2}
For each root system $\Phi$ of type $A$ or $C$ and rank at least three,
and each $L\in\N$, there exists a constant $C(\Phi,L)$ with the
following property. For every $m\geq2$, if $w$ is a root word of
length at most $L$ with matrix value one over $\Z/m\Z$, then
$[w,X_\alpha(t)]$ has area at most $C(\Phi,L)$ for every root
$\alpha$ and every $t\in\Z/m\Z$.
\end{lemma}
\begin{proof}
Otherwise, for each $\nu$ choose a modulus $m_\nu\geq2$, a root word
$w_\nu$ of length at most $L$ with matrix value one over $\Z/m_\nu\Z$,
and a root generator whose commutator with $w_\nu$ has area greater
than $\nu$. Fix a nonprincipal ultrafilter
$\omega$ on $\N$. On an $\omega$-large set the lengths, signs and root
indices are constant. The parameters therefore give a word $w$ and a
root generator $X_\alpha(t)$ over $\prod_\omega \Z/m_\nu\Z$. Matrix
multiplication uses only ring operations, so $w$ has matrix value one.
By the centrality theorem of van der Kallen in type $A$
\cite[\S2.6, Corollary~1]{vdK} and of Lavrenov in type $C$ \cite{Lav},
the commutator $[w,X_\alpha(t)]$ is trivial in the Steinberg group over
this ultraproduct.

In the free group this commutator is thus a product of some finite
number $b$ of conjugates of relators or their inverses. Choose
representing sequences for all parameters, including those in the
conjugating words. The parameters of each Chevalley relation are given
by integral polynomials. Hence the finitely many ring identities used
to specify these relators and to carry out the free cancellations hold
simultaneously on an $\omega$-large set. On that set the commutators
have area at most $b$, a contradiction for $\nu>b$.
\end{proof}

\subsection{Correction of permutation actions}

For the application to central extensions it is useful to distinguish
the group whose labels we correct from its matrix quotient. Let
$\Lambda$ be a finitely presented group mapping onto $\SL(d,\Z)$ with
$d\geq6$ or $\Sp(2g,\Z)$ with $g\geq5$.
Suppose that the integral root maps have lifts
$\widetilde x_\alpha:\Z\to\Lambda$ which are homomorphisms and whose
images generate $\Lambda$. We use $\widetilde x_\alpha(1)$ and their
inverses as generator labels. Let $D\leq Z(\Lambda)$ and
suppose that $\Lambda/D$ has property~(T) and admits an expanding sofic
approximation $\sigma_n$ on $X_n$ with these labels.

Assume that on a common flexible enlargement $W_n$ the root groups have
the lifts constructed in Section~\ref{sec:column}. More precisely, for
each $\alpha$ the image of $\widetilde x_\alpha(\Z)$ in
$\Lambda/D$ is a copy of $\Z$ central in an infinite
Kazhdan subgroup $P_\alpha$ of $\Lambda/D$.
The map $T_{\alpha,n}:\Z\to\Sym(W_n)$ is a lift along
the restriction to $P_\alpha$ in the sense of Section~\ref{sec:powers}.
We further assume that the Chevalley commutator relations of
Proposition~\ref{prop:stein} hold for these permutations with errors
tending uniformly to zero over the parameters.

\begin{proposition}\label{prop:finite}
Under these assumptions the approximation admits a flexible correction
by finite actions of $\Lambda$. Every element of $\Lambda\setminus D$
has nontrivial image in a finite quotient of $\Lambda$.
\end{proposition}
\begin{proof}
Fix any sequence $m_n\geq2$ such that $m_n$ is divisible by the
orders of all the permutations $T_{\alpha,n}(1)$. Each $T_{\alpha,n}$ then factors through
$\Z/m_n\Z$. Let $Q_n$ be the image of the integral matrix group under
reduction modulo $m_n$. By bounded elementary generation
\cite[Theorem~A]{KPV}, every integral matrix in the group is a product
of at most $N=N(\Phi)$ root elements. Reduction gives the same bound
in $Q_n$.
For $g\in Q_n$ choose a word $w_n(g)$ of length at most $N$
representing $g$, taking the empty word for the identity and the
one-letter word for each nonidentity root element. These choices are
consistent since distinct matrix root subgroups intersect trivially
and the parameter in each is unique. Substituting $T_{\alpha,n}(t)$
for each letter $x_\alpha(t)$ gives a permutation $\psi_n(g)$ of $W_n$.

To compare two such words under multiplication, put
$D_n(g,h)=\psi_n(g)\psi_n(h)\psi_n(gh)^{-1}$. Its defining word has
length at most $3N$ and matrix value one over $\Z/m_n\Z$.
Write $\epsilon_n$ for the largest error of a Steinberg relation over
this ring. The parameters lift to $\Z$ and the root maps factor
through the residue ring, so our assumptions give $\epsilon_n\to0$.
By bi-invariance of the Hamming distance, a word of area $b$ evaluates
within $b\epsilon_n$ of the identity. Lemma~\ref{lem:k2} therefore gives
\begin{equation}\label{eq:defect}
 \sup_{g,h\in Q_n}\max_\alpha\sup_{t\in\Z/m_n\Z}
 d_{W_n}\bigl([D_n(g,h),T_{\alpha,n}(t)],\id\bigr)
 \leq C(\Phi,3N)\epsilon_n\longrightarrow0 .
\end{equation}

Taking $t=1$ in \eqref{eq:defect}, we see that the defects
almost commute with the original generator labels, uniformly in $g,h$.
We can consequently locate them in the group of almost automorphisms
of the expander $X_n$. Indeed, restricting $D_n(g,h)$ to the points
of $X_n$ mapped back into $X_n$ gives a partial bijection. Its missing
domain and range each have size at most $\abs{W_n\setminus X_n}$.
Restriction therefore changes each generator's commutation error by
$o(1)$ uniformly, after renormalizing on $X_n$. If $\alpha_n$ denotes
the supremum of these partial-bijection defects, the construction of
Section~\ref{sec:clusters} with prescribed scale
$\sup_{j\geq n}\alpha_j+1/n$ gives, on a subsequence, a finite group
$H_n$ containing the classes of all the restrictions. Completing its
representatives on $X_n$ and extending them by the identity to $W_n$
gives
\begin{equation}\label{eq:approxD}
 \sup_{g,h\in Q_n}\min_{a\in H_n}
 d_{W_n}\bigl(D_n(g,h),\widehat a\bigr)\longrightarrow0 .
\end{equation}
By \eqref{eq:cluster} their multiplication errors tend uniformly to zero
and distinct representatives have distance at least $1-o(1)$.

We also need to commute these representatives past a bounded word.
For any sequence $a_n\in H_n$, the permutation $\widehat a_n$ almost
commutes with every fixed generator label, hence with the labels of
all fixed elements of each $P_\alpha$. It preserves uniform measure,
so Lemma~\ref{lem:powers}, applied to this map and the lift
$T_{\alpha,n}$ on both sides, gives commutation uniformly over the
whole root subgroup. There are finitely many roots and each word has
at most $N$ letters. Since the sequence $a_n$ was arbitrary, we obtain
\begin{equation}\label{eq:repcomm}
 \sup_{a\in H_n,\ g\in Q_n}
 d_{W_n}\bigl(\widehat a\psi_n(g),\psi_n(g)\widehat a\bigr)
 \longrightarrow0 .
\end{equation}

Keep all permutations $\widehat a\psi_n(g)$ over each $g$. On the
finite set $E_n=H_n\times Q_n$ put $p_n(a,g)=g$ and
$\Phi_n(a,g)=\widehat a\psi_n(g)$. If $x=(a,g)$ and $y=(b,h)$,
choose $c\in H_n$ as in \eqref{eq:approxD} for $D_n(g,h)$. We have,
uniformly in $x,y$,
\[
 \Phi_n(x)\Phi_n(y)
 \sim\widehat a\widehat b\,\psi_n(g)\psi_n(h)
 =\widehat a\widehat b\,D_n(g,h)\psi_n(gh)
 \sim\widehat{abc}\,\psi_n(gh).
\]
Here the first comparison uses \eqref{eq:repcomm}, and the last uses
\eqref{eq:approxD} and \eqref{eq:cluster}. Since the images of
distinct elements in the fibre over $gh$ have distance at least
$1-o(1)$, for large $n$ there is a unique element in that fibre whose
image is closest to $\Phi_n(x)\Phi_n(y)$. We take it as the product
$xy$. By construction
$\delta_n=\sup_{x,y}d_{W_n}(\Phi_n(xy),\Phi_n(x)\Phi_n(y))\to0$.

The same separation gives the group laws. Indeed, $(xy)z$ and $x(yz)$
lie in the same fibre and their images are within $4\delta_n$ of one
another. Hence they are equal. We have $\widehat1=\id$ and
$\psi_n(1)=\id$, so $(1,1)$ is an identity. If $xy=xz$, then
$p_n(y)=p_n(z)$ and the images of $y,z$ have distance at most
$2\delta_n$. Hence $y=z$, and right cancellation follows in the same
way. All translations of the finite set $E_n$ are therefore bijective.
Thus $E_n$ is a finite group and $p_n$ is a homomorphism.

We next lift the reduction $\Lambda\to Q_n$ to $E_n$. Assign to
$\widetilde x_\alpha(1)$ the element $y_\alpha=(1,x_\alpha(1))$ over
the corresponding generator of $Q_n$. The one-letter representative
gives $\Phi_n(y_\alpha)=T_{\alpha,n}(1)$. For a fixed defining
relator $v$ of length $k$, the element $v(y_\alpha)$ lies over $1$.
Its image under $\Phi_n$ is within $2k\delta_n$ of the corresponding
word in the $T_{\alpha,n}(1)$, allowing for inverses. This word is
$o(1)$ from the identity because each generator agrees asymptotically
with its original label. Separation in the identity fibre now gives
$v(y_\alpha)=(1,1)$ for large $n$.
There are only finitely many defining relators on these generators, so
we obtain a homomorphism $\lambda_n:\Lambda\to E_n$ lifting reduction.
For each fixed $u\in\Lambda$, the same fixed-word estimate shows that
$\Phi_n(\lambda_n(u))$ agrees asymptotically with $\sigma_n(uD)$.
In particular $\lambda_n(u)\ne1$ for large $n$ whenever $u\notin D$.

Finally Becker and Chapman's theorem \cite[Theorem~1.2]{BC} applied
to $\Phi_n$ gives a finite action of $E_n$ on $Y_n\supseteq W_n$
uniformly $o(1)$-close to $\Phi_n$, with $\abs{Y_n}/\abs{W_n}\to1$.
Pulling it back by $\lambda_n$ gives the required correction on the
subsequence. We may start with any subsequence, so the subsequence
criterion in Section~\ref{sec:red} gives a correction of the original
approximation.
\end{proof}

For $\Lambda=\SL(d,\Z)$ the correction can be made to factor through
reduction at the level $m_n$ chosen in Section~\ref{sec:column}.
Indeed, using these levels in the proof of Proposition~\ref{prop:finite},
put $s_{\alpha,n}(t)=(1,x_\alpha(t))$
in $E_n$ for $t\in\Z/m_n\Z$. The one-letter representatives give
$\Phi_n(s_{\alpha,n}(t))=T_{\alpha,n}(t)$. By additivity the product
of the images at $t,u$ is exactly the image at $t+u$. The multiplication
rule in $E_n$ therefore gives
$s_{\alpha,n}(t)s_{\alpha,n}(u)=s_{\alpha,n}(t+u)$. Hence
$\lambda_n(x_\alpha(m_n))=1$ for every $\alpha$. These elements normally
generate the principal congruence subgroup of level $m_n$
\cite[Theorem~1.1]{Put}. Thus the action obtained on this subsequence
factors through reduction modulo $m_n$. Taking the infimum in the
definition of $e(X_n)$ only over actions factoring through this
reduction, the same subsequence argument gives the assertion for the
whole sequence.

\begin{proof}[Proof of Theorem~\ref{thm:main}]
Both $\SL(d,\Z)$ and $\Sp(2g,\Z)$ are finitely presented \cite{BS}.
Fix either group and an expanding sofic approximation of one of its
central quotients. By Proposition~\ref{prop:stein} we obtain lifts
with respect to the Kazhdan subgroups of Section~\ref{sec:column}
which satisfy the root relations uniformly.
Proposition~\ref{prop:finite} therefore corrects the approximation to
a finite action of the original group. Lemma~\ref{lem:red} now gives the
assertion for arbitrary asymptotic actions by taking disjoint unions.
\end{proof}

\section{More non-sofic groups}\label{sec:nonsofic}

\subsection{The Bowen--Burton groups}

Fix $d\geq6$ and put $H=\mathrm{PSL}(d,\Z)$. Let $A,B\leq H$ be
the free subgroups of rank four in \cite[Lemma~3.1]{BB}. The first
is profinitely dense, the second is supported on the first two
coordinates, and together they generate their free product $C=A*B$.
An isomorphism $A\to B$ extends to an involution $\omega$ of $C$
by taking the inverse isomorphism on $B$. The mod~$2$ HNN extension
and the associated amalgam are, respectively,
\[
 M=\langle H,t\mid t^2=1,\ tat^{-1}=\omega(a)\ (a\in A)\rangle,
 \qquad D=H*_C H ,
\]
where the two embeddings of $C$ in the amalgam are the inclusion and
its composite with $\omega$. Indeed, the involution interchanging the
two copies of $H$ in $D$ respects these identifications. Adjoining it
and eliminating the second copy gives the displayed presentation of
$M$. Thus $D$ is the kernel of the homomorphism $M\to\Z/2\Z$
sending $t$ to the nonidentity element and $H$ to the identity.

\begin{proof}[Proof of Corollary~\ref{cor:bowen}]
Suppose that $G$ is flexibly $P$-stable and $N$ is a finite normal
subgroup. Pull back an asymptotic action of $G/N$ to $G$ and let
$\tau_n$ be a flexible correction on $Y_n$. Each element of $N$ fixes
a proportion tending to one under $\tau_n$. Since $N$ is finite, its
common fixed set has the same property. This set is $G$-invariant by
normality. Retain the action there and give its complement the trivial
action. The resulting correction on $Y_n$ factors through $G/N$.
Applying this observation to the centre of $\SL(d,\Z)$ proves flexible
$P$-stability of $H$ also in even dimensions.

In particular, every sofic approximation of $H$ is asymptotically
conjugate to one by finite actions, since each nonidentity element
still moves a proportion tending to one after correction. The subgroups
$A,B$ satisfy the orbit and expansion hypotheses verified in
\cite[\S3]{BB}. The free product description above supplies the
involution for every choice of isomorphism $A\to B$.
Thus \cite[Theorem~2.1]{BB} gives non-soficity of $M$. If $D$ were
sofic, its extension by the group of order two would be sofic as well
\cite{ES}. This proves the assertion for $D$.
\end{proof}

\subsection{Deligne's central extension}\label{sec:deligne-cover}

We prove Corollary~\ref{cor:deligne} and the remark following it
together. Write $p:E_g\to\Sp(2g,\Z)$ for the covering map restricted
to $E_g$ and choose a generator $z$ of its kernel $Z$. In order to
contradict Deligne's theorem, we shall show that a sofic approximation
would give a finite quotient in which $z^2$ survives.

\begin{proof}[Proof of Corollary~\ref{cor:deligne}]
Put $L=E_g/N$, where $N$ is trivial or $N=mZ$ with $m\geq3$. In the
given range $E_g$ is the universal central extension of the integral
symplectic group \cite[Introduction]{BCRR}. In particular $E_g$ and
$L$ are perfect. Each real root subgroup has a unique continuous
homomorphic lift to the covering group, since it is simply connected.
Let $H\leq L$ be generated by the images of the resulting lifts of
$x_\alpha(1)$. Their projections generate $\Sp(2g,\Z)$,
so $L=H(Z/N)$, whence $[L,L]\leq H$ and $H=L$.

Moreover $L$ is finitely presented. Indeed, lift the root generators
of a finite presentation of $\Sp(2g,\Z)$, adjoin the central generator
$z$, and equate each lifted relator to the power of $z$ it represents
in $E_g$. These are defining relations for $E_g$, since a word trivial
in the base reduces to a power of $z$ and the kernel is infinite cyclic.
Adding $z^m=1$ gives the corresponding presentation of $E_g/mZ$.
Since the lifted root elements generate $L$, we can eliminate $z$
from either presentation.

The universal covering Lie group of $\Sp(2g,\R)$ has
property~(T), as does its lattice $E_g$
\cite[Theorems~3.5.4 and~1.7.1]{BHV}. Hence $L$ has property~(T).
Suppose that $L$ is sofic. Applying Kun's theorem and choosing one
component at each stage as at the end of the proof of
Lemma~\ref{lem:red}, we obtain an expanding sofic approximation of $L$.

We wish to apply Proposition~\ref{prop:finite} with $\Lambda=L$ and
$D=\{1\}$. To this end we check that the construction in
Section~\ref{sec:column} applies to the lifted roots. We need the
symmetric shears on summands of rank at most three to lift compatibly,
with the same conjugation formulas, and to be central in Kazhdan
subgroups. For the passage from fixed transvections to arbitrary
powers we also need the auxiliary subgroup of $\SL(5,\Z)$ used
in \eqref{eq:roottransport}.

Let $P_W$ be one of the pointwise stabilizers of rank-one, rank-two or
rank-three summands used there, and let
$\widehat P_W$ be its inverse image in $L$. The real vector group of
symmetric shears $B\mapsto u_W(B)$ lifts uniquely to the universal
cover. Restriction to any of its real rank-one shear lines agrees with
the unique lift of that line. In particular the integral decomposition
of $S_{ij}$ into three rank-one shears holds in the covering group as
well. Restriction to the root axes gives the lifts already chosen.
Conjugation by an element lying above $s\in P_W$ fixes the
lifted vector group pointwise, since conjugation fixes its projection
and both lifts agree at the identity. The same uniqueness shows that
a lift of $s\in\SL(W)$ acts by $B\mapsto sBs^{\mathsf t}$. These
identities descend to $L$.

We claim that $\widehat P_W$ has property~(T). Put
$h=g-\operatorname{rank}W\geq2$. The inclusion of the real symplectic
Levi factor induces an isomorphism on fundamental groups. Indeed, on
maximal compact subgroups this is the block inclusion
$\mathrm U(h)\hookrightarrow\mathrm U(g)$, and the
determinant induces an isomorphism on both fundamental groups.
Consequently the inverse image of the integral Levi factor in $E_g$
is $E_h$ and contains the full deck group. Its image in $L$ thus has
property~(T) and contains $Z/N$. In a unitary representation of
$\widehat P_W$, almost invariant unit vectors approach the subspace
fixed by this Levi factor and hence also the subspace fixed by $Z/N$.
Orthogonal projection onto the latter commutes with $\widehat P_W$.
The normalized projections are therefore almost invariant in a
representation of $P_W$. Since $P_W$ has property~(T) by
Section~\ref{sec:column}, this representation has a nonzero invariant
vector, proving the claim.

Finally, for each rank-five summand $W$, the copy of $\SL(5,\R)$
acting on $W\oplus W^*$ lifts
homomorphically to the universal covering group. Indeed, the induced
map on fundamental groups is a homomorphism from $\Z/2\Z$ to $\Z$.
Thus the auxiliary Kazhdan subgroup of $\SL(5,\Z)$ used in
Section~\ref{sec:column} embeds in $L$, and its central root subgroup
is the canonical lift by uniqueness on the real root line. Its action
on the finite groups of symmetric matrices factors through the
projection to $\SL(5,\Z)$. Thus all the comparisons in the proof of
Proposition~\ref{prop:stein} apply.
The resulting lifted permutations satisfy the Chevalley relations
uniformly, so Proposition~\ref{prop:finite} applies to $L$ with the
finite presentation above. The image of $z^2$ in $L$ is nontrivial.
Its label therefore moves a proportion tending to one, and the
proposition gives a finite quotient of $L$ in which this image is
nontrivial. Composing with $E_g\to L$ contradicts Deligne's theorem.
\end{proof}

In fact, for $g\geq5$ every homomorphism $f:E_g\to S$ to a sofic group factors
through $E_g/2Z$. Indeed, if $N=Z\cap\ker f$, the map $(p,f)$ embeds
$E_g/N$ into the product $\Sp(2g,\Z)\times S$, which
is sofic. Corollary~\ref{cor:deligne} and the remark following it force $2Z\subseteq N$. The
quotient $E_g/2Z$ is itself residually finite. Reduction modulo
integers separates elements with nontrivial projection to the
symplectic group, and the finite quotient of \cite{BCRR} detects the
remaining central involution.

\section*{Work in preparation}

In ongoing joint work, the author and several collaborators have
extended Theorem~\ref{thm:main} to arithmetic subgroups of connected
absolutely almost simple groups of relative rank at least three over
number fields. In particular, the bounds for $\SL$ and $\Sp$ become $d\geq4$ and $g\geq3$,
respectively. Further extensions of these results are work in progress.

In separate work, Alon Dogon \cite{Dogon} extended our methods to prove
flexible Hilbert--Schmidt stability of $\Sp(16,\Z)$ and
non-hyperlinearity of its Deligne central extension $E_8$.

\subsection*{Use of artificial intelligence}
The author used OpenAI's ChatGPT in developing the proof and preparing
the manuscript.

\subsection*{Acknowledgment}
The author thanks Lewis Bowen for helpful comments.

\end{document}